\documentclass[11pt,reqno]{amsart}
\usepackage[letterpaper, total={6in, 8in}, left=1.25in, top=1.5in]{geometry}

\usepackage{amsmath}
\usepackage{amsfonts}
\usepackage{amssymb}
\usepackage{graphicx}
\usepackage{color}
\usepackage{hyperref}
\numberwithin{equation}{section}
\newtheorem{theorem}{Theorem}[section]

\newtheorem{lemma}[theorem]{Lemma}

\theoremstyle{remark}

\newcommand{\R}{\mathbb R}
\newcommand{\ov}{\overline}
\newcommand{\eps}{\varepsilon}
\newcommand{\p}{\partial}
\DeclareMathOperator{\diam}{diam}
\newcommand{\E}{\mathcal E}
\newcommand{\bd}{\p\Omega}
\newcommand{\ds}{\,d\sigma}
\newcommand{\dt}{\,d\theta}
\newcommand{\norm}[1]{\lVert #1\rVert}
\newcommand{\ratio}{\mathcal R}

\begin{document}

\title[A PPW inequality for Robin eigenvalues]{A Payne--P\'olya--Weinberger inequality for Robin eigenvalues on convex planar domains}

\author{Yi Gao} 
\address{School of Mathematical Sciences, Soochow University, Suzhou, 215006, China}
\email{yigao\underline{~}1@163.com}

\author{Kui Wang} 
\address{School of Mathematical Sciences, Soochow University, Suzhou, 215006, China}
\email{kuiwang@suda.edu.cn}

\author{Anqiang Zhu}
\address{School of Mathematics and Statistics, Wuhan University, Wuhan 430072, China}
\thanks{Corresponding author. Email: \href{mailto:aqzhu.math@whu.edu.cn}{aqzhu.math@whu.edu.cn} (A. Zhu).}
\email{aqzhu.math@whu.edu.cn}


\begin{abstract}
Let $\Omega$ be a bounded convex domain in $\R^2$ and let $B_R$ be a disk of the same area. We prove that there exists a universal constant $\beta_*>0$ such that, whenever $\beta R\geq\beta_*$, the ratio of the second to the first Robin eigenvalue of $\Omega$ is bounded above by that of $B_R$, with equality if and only if $\Omega$ is a disk. The same threshold applies to all bounded convex planar domains of a given area.  This proves the planar case of Laugesen's Conjecture~G~\cite{L19} for sufficiently large positive Robin parameters.
\end{abstract}
\maketitle

\section{Introduction}
Payne, P\'olya and Weinberger \cite{PPW} proved that the ratio of the first two Dirichlet eigenvalues of a bounded planar domain is bounded above by $3$ and conjectured that the best upper bound is attained by the disk. This conjecture was proved by Ashbaugh and Benguria \cite{AB92}. More precisely, for any bounded Lipschitz domain $\Omega\subset\R^2$,
\begin{align*}
 \frac{\lambda_2^D(\Omega)}{\lambda_1^D(\Omega)}
 \leq \frac{\lambda_2^D(B)}{\lambda_1^D(B)}
 =\frac{j_{1,1}^2}{j_{0,1}^2},
\end{align*}
where $\lambda_i^D(\Omega)$ denotes the $i$th Dirichlet eigenvalue of the Laplacian on $\Omega$, $B$ is a disk and $j_{m,1}$ is the first positive zero of the Bessel function $J_m$. Equality holds if and only if $\Omega$ is a disk.
The Payne--P\'olya--Weinberger inequality has also been studied on Riemannian manifolds. For a domain contained in a hemisphere of $\mathbb S^n$, Ashbaugh and Benguria \cite{ABS} proved that the ratio of the first two Dirichlet eigenvalues is bounded above by that of a geodesic ball of the same volume. In hyperbolic space $\mathbb H^n$, Benguria and Linde \cite{BLH} proved that
\begin{align*}
 \lambda_2^D(\Omega)\leq\lambda_2^D(B^*)\quad\text{if}\quad
 \lambda_1^D(\Omega)=\lambda_1^D(B^*),
\end{align*}
where $B^*$ is a geodesic ball in $\mathbb H^n$. They also showed that the ratio of the first two Dirichlet eigenvalues of a geodesic ball in $\mathbb H^n$ decreases with its radius. More generally, Edelen \cite{Edelen} obtained upper bounds for the gap between the first two Dirichlet eigenvalues in terms of the first eigenvalue under suitable curvature assumptions.

In this paper, we consider the Robin eigenvalue problem on a bounded convex domain $\Omega\subset\R^2$,
\begin{align}\label{problem}
 \begin{cases}
 -\Delta u=\lambda u,&\quad\text{in }\Omega,\\
 \dfrac{\p u}{\p\nu}+\beta u=0,&\quad\text{on }\p\Omega,
 \end{cases}
\end{align}
where $\nu$ denotes the unit outer normal, and $\beta$ is a positive constant. Since $\Omega$ is a bounded convex domain, its boundary is Lipschitz. Throughout this paper, the Robin boundary condition is understood in the weak sense. It is well known that the eigenvalues of \eqref{problem} satisfy
\begin{align*}
 0<\lambda_1^\beta(\Omega)<\lambda_2^\beta(\Omega)\leq\lambda_3^\beta(\Omega)\leq\cdots\longrightarrow+\infty,
\end{align*}
with each eigenvalue repeated according to its multiplicity. Let $u_i$ be an eigenfunction corresponding to $\lambda_i^\beta(\Omega)$ such that $\int_\Omega u_i u_j\,dx=\delta_{ij}$. By the variational characterization of $\lambda_k^\beta(\Omega)$, we have
\begin{align}\label{minmax}
 \lambda_k^\beta(\Omega)=\inf_{\substack{0\ne v\in H^1(\Omega)\\
 \int_\Omega vu_i\,dx=0,\ 1\leq i<k}}
 \frac{\int_\Omega|\nabla v|^2\,dx+\beta\int_{\p\Omega}v^2\,d\sigma}
 {\int_\Omega v^2\,dx}.
\end{align}
For positive Robin parameters, the Faber--Krahn inequality was proved by Bossel \cite{Bossel} in dimension two and by Daners \cite{Daners} in arbitrary dimensions. For comparison theorems for the first Robin eigenvalue of the $p$-Laplacian and the Robin heat kernel on Riemannian manifolds, we refer to Li and Wang \cite{LW,LWH}. Recently, Chen, Wang and Zhu \cite{CWZ} established Faber--Krahn type inequalities for the first Robin eigenvalue of the weighted Laplacian in Euclidean and hyperbolic spaces.
For a range of negative Robin parameters, Freitas and Laugesen \cite{FL} proved that the ball maximizes the second Robin eigenvalue among bounded Lipschitz domains of given volume in $\R^n$. Li, Wang and Wu \cite{LWW} extended this result to hyperbolic spaces. For the weighted Laplacian, The authors \cite{GWZ} obtained a corresponding isoperimetric inequality for domains symmetric about the origin.

Concerning the ratio of the first two Robin eigenvalues, Payne and Schaefer \cite{PS01} asked whether the disk maximizes this ratio for all positive boundary parameters or at least for a suitable range of the parameters. For positive $\beta$, the convex case of Laugesen's Conjecture~G~\cite{L19} asks whether
\begin{align*}
 \frac{\lambda_2^\beta(\Omega)}{\lambda_1^\beta(\Omega)}
 \leq \frac{\lambda_2^\beta(B_R)}{\lambda_1^\beta(B_R)}
\end{align*}
holds for all bounded convex domains $\Omega\subset\R^n$, where $B_R$ is the ball of the same volume as $\Omega$.
The convexity assumption plays an important role here. For each fixed $\beta>0$, Dai and Sun \cite[Theorem 1.4 and Section 7]{DS} constructed a sequence of smooth simply connected planar domains of prescribed area whose diameters tend to infinity and for which the ratio of the first two Robin eigenvalues tends to infinity. It is interesting to observe that for convex domains the ratio tends to one. In fact, we prove in Lemma \ref{thin} that for any sequence of bounded convex planar domains $\Omega_j$ of prescribed area with $\diam\Omega_j\to+\infty$,
\begin{align*}
 \lim_{j\to\infty}\frac{\lambda_2^{\beta_j}(\Omega_j)}{\lambda_1^{\beta_j}(\Omega_j)}=1,
\end{align*}
provided that $\inf_j\beta_j>0$.

We next recall a sufficient condition for the comparison with the disk of the same area. For simplicity, assume that $\Omega$ is a bounded connected $C^2$ domain in $\R^2$ of area $\pi$ and write $B=B_1$. Let $u_1$ be a positive first Robin eigenfunction and set
\begin{align*}
 M=\max_{\p\Omega}u_1,\qquad
 r_0=\left(\frac{|\{x\in\Omega:u_1(x)>M\}|}{\pi}\right)^{1/2},
 \qquad r_1=\left(\frac{\lambda_1^\beta(B)}{\lambda_1^\beta(\Omega)}\right)^{1/2}.
\end{align*}
Dai and Shi \cite[Corollary 1.3]{DShi} obtained the desired inequality under the assumption $r_0\geq r_1$. Dai and Sun \cite[Theorems 1.1 and 1.2]{DS} characterized the equality case and improved the upper bound when $r_0<r_1$ by varying the Robin parameter on the comparison disk. The restriction on $r_0$ arises naturally in the rearrangement argument, since the superlevel sets $\{u_1>t\}$ are compactly contained in $\Omega$ for $t>M$.
For each fixed smooth domain $\Omega$ which is not a disk, Dai and Sun \cite[Proposition 2.2]{DS} observed that, as $\beta\to+\infty$,
\begin{align*}
 r_0\longrightarrow 1,\qquad
 r_1\longrightarrow\left(\frac{\lambda_1^D(B)}{\lambda_1^D(\Omega)}\right)^{1/2}<1.
\end{align*}
Thus $r_0\geq r_1$ for sufficiently large $\beta$. The desired inequality for a fixed domain also follows directly from the strict Dirichlet inequality and the convergence of the Robin eigenvalues to the Dirichlet eigenvalues, see \cite[Proposition 7.2]{DS}. In either argument the lower bound for $\beta$ depends on $\Omega$. It is natural to ask whether one can choose the same lower bound for all bounded convex planar domains of given area.

In this paper, we give an affirmative answer to this question.
\begin{theorem}\label{main}
There exists a universal constant $\beta_*>0$ with the following property. Let $\Omega\subset\R^2$ be a bounded convex domain and let $B_R$ be the disk with $|\Omega|=\pi R^2$. If $\beta R\geq\beta_*$, then
\begin{align}\label{ppw}
 \frac{\lambda_2^\beta(\Omega)}{\lambda_1^\beta(\Omega)}
 \leq\frac{\lambda_2^\beta(B_R)}{\lambda_1^\beta(B_R)}.
\end{align}
Equality holds if and only if $\Omega$ is a disk.
\end{theorem}

The key of Theorem~\ref{main} is that the lower bound $\beta_*/R$ is the same for all convex planar domains of area $\pi R^2$. In particular, we make no assumption on the superlevel sets of $u_1$. For every fixed $\beta>0$, the condition $r_0\geq r_1$ can fail even for smooth strictly convex domains arbitrarily close to the disk. We give an example in Appendix~\ref{example}. For this family of area-preserving perturbations of the disk, $1-r_0$ is of first order in the size of the perturbation, whereas $1-r_1$ is of second order or smaller.

The main difficulty in proving Theorem \ref{main} occurs when the domains approach a disk and $\beta$ tends to infinity simultaneously. In fact, the difference between the two Dirichlet eigenvalue ratios then tends to zero. In Section \ref{sect2}, we first exclude sequences of convex domains with unbounded diameters and use the equality case of the Dirichlet inequality to reduce the proof to this situation.

After a dilation matching the first eigenvalues, the difference of the two first eigenfunctions satisfies a homogeneous equation. In Section \ref{sect3}, we expand this difference in a Fourier series on an interior disk and obtain the estimate in Lemma \ref{interior} with a constant independent of the angular mode. In Section \ref{sect4}, we estimate the boundary terms using two layers, one of thickness $\beta^{-1}$ and the other of thickness depending on the displacement of the boundary. This allows us to treat arbitrary relative rates at which the domains approach the disk and $\beta^{-1}$ tends to zero. Finally, in Section \ref{sect5}, we use the area constraint and Green's formula to account for the change of the Robin parameter under dilation and complete the proof of Theorem \ref{main}.

\section{Reduction to domains converging to the disk}\label{sect2}
In what follows, we denote a domain of area $\pi$ by $D$ and put $B=B_1$. For simplicity, we write $\ratio_\beta(D)=\lambda_2^\beta(D)/\lambda_1^\beta(D)$. Making a change of variables in \eqref{minmax}, we obtain, for any $t>0$,
\begin{align}\label{scale}
 \lambda_k^\beta(tD)=t^{-2}\lambda_k^{t\beta}(D).
\end{align}
Thus, taking $t=R$ and $D=R^{-1}\Omega$ in \eqref{scale}, we see that it suffices to prove Theorem \ref{main} for $R=1$. We first study the case in which the diameters tend to infinity.

\begin{lemma}\label{thin}
Let $\{D_j\}$ be a sequence of bounded convex domains in $\R^2$ with $|D_j|=\pi$. If $\diam D_j\to+\infty$ and $\inf_j\beta_j>0$, then
\begin{align*}
 \lim_{j\to\infty}\ratio_{\beta_j}(D_j)=1.
\end{align*}
\end{lemma}
\begin{proof}
For simplicity, we omit the subscript $j$. Let $d=\diam D$. By a translation and a rotation, we may assume that $(0,0)$ and $(d,0)$ are two points on $\p D$ realizing the diameter of $D$. By the convexity of $D$, we can write
\begin{align*}
 D=\{(x,y)\in\R^2:0<x<d,\ f_-(x)<y<f_+(x)\},
\end{align*}
where $f_+$ and $-f_-$ are nonnegative concave functions vanishing at $0$ and $d$. Let $w(x)=f_+(x)-f_-(x)$ and $W_0=\max w(x)$. It follows from the concavity of $w$ that
\begin{align*}
 \frac{dW_0}{2}\leq\int_0^d w(x)\,dx=\pi\leq dW_0.
\end{align*}
For $l>0$, let $\mu(l)$ be the first Robin eigenvalue on $(-l/2,l/2)$ with parameter $\beta$. By symmetry and simplicity, the first eigenfunction is a multiple of $\cos(ky)$, where $k=\sqrt{\mu(l)}$ satisfies
\begin{align*}
 k\tan(kl/2)=\beta,\qquad 0<kl<\pi.
\end{align*}
Since the left hand side is strictly increasing in both $k$ and $l$ in this range, $\mu(l)$ is strictly decreasing in $l$. If $kl\leq\pi/2$, then $\beta\leq Ck^2l$. If $kl>\pi/2$, then $k^2>\pi^2/(4l^2)$. Hence
\begin{align}\label{interval}
 \mu(l)\geq c\min\{\beta/l,1/l^2\}.
\end{align}
For any $v\in H^1(D)$, using $d\sigma\geq dx$ on each of the two graphs, we have
\begin{align*}
 &\int_D|\nabla v|^2\,dxdy+\beta\int_{\p D}v^2\,d\sigma\\
 \geq{}&\int_0^d\left(\int_{f_-(x)}^{f_+(x)}v_y^2\,dy
 +\beta v(x,f_-(x))^2+\beta v(x,f_+(x))^2\right)dx\\
 \geq{}&\int_0^d\mu(w(x))\int_{f_-(x)}^{f_+(x)}v^2\,dy\,dx
 \geq\mu(W_0)\int_D v^2\,dxdy .
\end{align*}
For the first inequality one may first take $v$ smooth on $\ov D$ and then use density and the trace theorem. The one-dimensional variational inequality applies on almost every vertical segment, where the endpoint traces agree with those of $v$. Taking the infimum over all nonzero $v\in H^1(D)$, we obtain
\begin{align}\label{lower}
 \lambda_1^\beta(D)\geq\mu(W_0).
\end{align}

Next we estimate $\lambda_2^\beta(D)$. Let $w(x_0)=W_0$. Without loss of generality, we may assume that $x_0\leq d/2$. For any $0<\eta<1/8$, let
\begin{align*}
 I=(x_0+\eta d/4,x_0+\eta d/2).
\end{align*}
For $x\in I$, $w(x)\geq W_0(d-x)/(d-x_0)\geq(1-\eta)W_0$. Moreover, for $F=f_+$ or $-f_-$, we have
\begin{align*}
 -\frac{F(x)}{d-x}\leq F'(x)\leq\frac{F(x)}x
\end{align*}
at each point of differentiability. It follows that $|f_+'|+|f_-'|\leq CW_0/(\eta d)=:\xi$ almost everywhere on $I$.

Let $U$ be the first eigenfunction on $(-W_0/2,W_0/2)$ with $\int U^2\,dz=1$. For $v\in H^1_0(I)$, define $F(x,y)=v(x)U(z)$ if $x\in I$ and zero otherwise, where
\begin{align*}
 z=\frac{W_0}{w(x)}(y-m(x)),\qquad m(x)=\frac{f_+(x)+f_-(x)}2.
\end{align*}
Since $v$ vanishes at the endpoints of $I$, the extension of $F$ by zero belongs to $H^1(D)$. Making the change of variables from $y$ to $z$ and using the normalization of $U$, we obtain
\begin{align*}
 \int_D F^2\,dxdy=\int_I\frac{w(x)}{W_0}v^2\,dx
 \geq(1-\eta)\int_I v^2\,dx.
\end{align*}
To estimate the Dirichlet integral of $F$, we first note that
\begin{align*}
 z_x=-\frac{W_0m'}{w}-\frac{zw'}w,\qquad z_y=\frac{W_0}{w}.
\end{align*}
Since $|z|\leq W_0/2$ and $w\geq(1-\eta)W_0$ on $I$, it follows from the estimates of $f_+'$ and $f_-'$ that $|z_x|\leq C\xi$. Thus, differentiating $F$ with respect to $x$ and $y$, respectively, we have
\begin{align*}
 \int_D F_x^2\,dxdy
 \leq 2\int_I v'^2\,dx+C\xi^2\mu(W_0)\int_I v^2\,dx
\end{align*}
and
\begin{align*}
 \int_D F_y^2\,dxdy=\int_I\frac{W_0}{w(x)}v^2\,dx\int_{-W_0/2}^{W_0/2}U'^2\,dz,
\end{align*}
where we used $$\int_{-W_0/2}^{W_0/2}U'^2\,dz\leq\mu(W_0)$$ in the first inequality. On the other hand, along the graphs of $f_\pm$ over $I$, we have $z=\pm W_0/2$ and $d\sigma\leq(1+C\xi^2)\,dx$. Hence
\begin{align*}
 \int_{\p D}F^2\,d\sigma
 \leq(1+C\xi^2)\big(U(-W_0/2)^2+U(W_0/2)^2\big)\int_Iv^2\,dx .
\end{align*}
Recall that $U$ is a normalized first Robin eigenfunction on $(-W_0/2,W_0/2)$. Therefore, combining the last two estimates and using $W_0/w(x)\leq(1-\eta)^{-1}$, we obtain
\begin{align*}
 \int_D F_y^2\,dxdy+\beta\int_{\p D}F^2\,d\sigma
 \leq\left(\frac1{1-\eta}+C\xi^2\right)\mu(W_0)\int_Iv^2\,dx .
\end{align*}
Now let $v$ vary in the space spanned by the first two Dirichlet eigenfunctions on $I$. Then the corresponding functions $F$ form a two-dimensional subspace of $H^1(D)$ and $\int_Iv'^2\,dx\leq 4\pi^2|I|^{-2}\int_Iv^2\,dx$. Substituting the above estimates into the Rayleigh quotient of $F$ and noting that $|I|=\eta d/4$, we deduce from the min--max principle that
\begin{align*}
 \lambda_2^\beta(D)\leq \left(\frac{1}{(1-\eta)^2}+C\xi^2\right)\mu(W_0)
       +\frac{C}{\eta^2d^2}.
\end{align*}
Dividing both sides by $\lambda_1^\beta(D)$ and using \eqref{lower}, we get
\begin{align*}
 1\leq\ratio_\beta(D)\leq\frac{1}{(1-\eta)^2}
 +C\xi^2+\frac{C}{\eta^2d^2\mu(W_0)}.
\end{align*}
Since $W_0\leq 2\pi/d$ and $\inf_j\beta_j>0$, it follows from \eqref{interval} that $d^2\mu(W_0)\to+\infty$. Letting $j\to\infty$ and then $\eta\to0$, we complete the proof.
\end{proof}

In view of Lemma~\ref{thin}, it remains to consider sequences of convex domains with uniformly bounded diameters. For this purpose, we shall need the following convergence result, in which both the domain and the Robin parameter are allowed to vary.
\begin{lemma}\label{compact}
Let $\{D_j\}$ be a sequence of bounded convex domains in $\R^2$ such that $\ov{D_j}$ converges to the closure of a bounded convex domain $D$ in the Hausdorff distance. If $\beta_j\to+\infty$, then for each $k\geq1$,
\begin{align*}
 \lim_{j\to\infty}\lambda_k^{\beta_j}(D_j)=\lambda_k^D(D).
\end{align*}
Moreover, the positive $L^2$-normalized first eigenfunctions, extended by zero outside $D_j$, converge in $L^2(\R^2)$ to the positive $L^2$-normalized first Dirichlet eigenfunction on $D$, extended by zero outside $D$.
\end{lemma}
\begin{proof}
For any $\eps>0$, by the variational characterization of $\lambda_k^D(D)$ and the density of $C^\infty_0(D)$ in $H^1_0(D)$, there exists a $k$-dimensional subspace $V\subset C^\infty_0(D)$ such that
\begin{align*}
 \sup_{0\ne v\in V}\frac{\int_D|\nabla v|^2\,dx}{\int_Dv^2\,dx}
 \leq\lambda_k^D(D)+\eps.
\end{align*}
To see that each compact subset of $D$ is eventually contained in $D_j$, translate the domains by a common vector so that $B_{2c}\subset D$ for some $c>0$. Write $\eta_j$ for the Hausdorff distance between the closures. The support functions of the closures differ by at most $\eta_j$ in every direction. Since the support function of $\ov D$ is at least $2c$, comparison of support functions gives
\begin{align*}
 (1-\eta_j/(2c))D\subset D_j\subset(1+\eta_j/(2c))D
\end{align*}
for large $j$. It follows that each compact subset of $D$ is contained in $D_j$ for all sufficiently large $j$. Applying this observation to the union of the supports of a basis of $V$, we obtain
\begin{align}\label{limsup}
 \limsup_{j\to\infty}\lambda_k^{\beta_j}(D_j)\leq\lambda_k^D(D).
\end{align}

Passing to a subsequence, we may assume that $\lambda_k^{\beta_j}(D_j)$ converges to its lower limit. Let $u_{i,j}$, $1\leq i\leq k$, be the corresponding first $k$ orthonormal Robin eigenfunctions on $D_j$. It follows from \eqref{limsup} that
\begin{align}\label{compactenergy}
 \int_{D_j}|\nabla u_{i,j}|^2\,dx+\beta_j\int_{\p D_j}u_{i,j}^2\,d\sigma\leq C .
\end{align}
By the preceding inclusions, $B_c\subset D_j\subset B_C$ for some positive constants $c,C$ independent of $j$. Let $R_j$ be the radial function of $D_j$. For completeness, the gauge $\gamma_j(x)=\inf\{t>0:x\in tD_j\}$ is subadditive by convexity and satisfies $\gamma_j(x)\leq |x|/c$. Hence
\begin{align*}
 |\gamma_j(x)-\gamma_j(y)|\leq |x-y|/c .
\end{align*}
In particular $1/R_j=\gamma_j$ on the unit circle is Lipschitz, as is $R_j$. Since the tangent line to $\p D_j$ is a supporting line wherever it exists, we have
\begin{align*}
 \frac{R_j^2}{\sqrt{R_j^2+R_j'^2}}=x\cdot\nu\geq c
\end{align*}
almost everywhere on $\p D_j$. Thus $R_j$ and $1/R_j$ are uniformly bounded in $W^{1,\infty}(\mathbb{S}^1)$. In particular, the mappings $F_j(r,\theta)=(rR_j(\theta),\theta)$ in polar coordinates and their inverses are uniformly Lipschitz. Extending $u_{i,j}\circ F_j$ from $B$ to $\R^2$ by a bounded extension operator and composing with $F_j^{-1}$, we get extensions bounded in $H^1(B_{2C})$.

By the Rellich compactness theorem and the almost everywhere convergence of the characteristic functions of $D_j$, after passing to a subsequence, we have
\begin{align*}
 u_{i,j}\chi_{D_j}\to u_i\quad\text{in }L^2(\R^2),\qquad
 (\nabla u_{i,j})\chi_{D_j}\rightharpoonup X_i\quad\text{in }L^2(\R^2,\R^2).
\end{align*}
Here the two expressions on the left denote the zero extensions of the functions and of their interior gradients, respectively. For any $Y\in C^\infty_0(\R^2,\R^2)$, integration by parts gives
\begin{align*}
 \left|\int_{D_j}(\nabla u_{i,j}\cdot Y+u_{i,j}\operatorname{div} Y)\,dx\right|
 &\leq\norm{Y}_\infty |\p D_j|^{1/2}
 \left(\int_{\p D_j}u_{i,j}^2\,d\sigma\right)^{1/2}\\
 &\leq C\norm{Y}_\infty\beta_j^{-1/2},
\end{align*}
where we used \eqref{compactenergy} and $|\p D_j|\leq 2\pi C$ by convexity. Letting $j\to\infty$ yields $X_i=\nabla u_i$ in the distributional sense. Since $u_i=0$ almost everywhere outside $D$ and $D$ is Lipschitz, we have $u_i|_D\in H^1_0(D)$.

Clearly, $\int_Du_i u_l\,dx=\delta_{il}$. For any real numbers $c_1,\cdots,c_k$ satisfying $\sum_{i=1}^k c_i^2=1$, we have
\begin{align*}
 \int_D\left|\nabla\sum_{i=1}^k c_i u_i\right|^2\,dx
 &\leq\liminf_{j\to\infty}\int_{D_j}
     \left|\nabla\sum_{i=1}^k c_i u_{i,j}\right|^2\,dx\\
 &\leq\liminf_{j\to\infty}\sum_{i=1}^k c_i^2\lambda_i^{\beta_j}(D_j)\\
 &\leq\liminf_{j\to\infty}\lambda_k^{\beta_j}(D_j).
\end{align*}
Taking the supremum over all such $c_i$ and using \eqref{limsup} proves the first assertion. To prove the second assertion, apply the same compactness argument with $k=1$ to any subsequence. By the convergence of the first eigenvalues, each limit has Dirichlet energy at most $\lambda_1^D(D)$ and has unit $L^2$ norm. It is therefore a first Dirichlet eigenfunction. Positivity and simplicity identify the limit uniquely, which proves convergence of the whole sequence.
\end{proof}

\medskip\noindent\textit{Reduction to the disk.} Suppose, to the contrary, that Theorem \ref{main} fails. By \eqref{scale}, there exist bounded convex domains $D_j\subset\R^2$ of area $\pi$, none of which is a disk, and $\beta_j\to+\infty$ such that
\begin{align}\label{contra}
 \ratio_{\beta_j}(D_j)\geq\ratio_{\beta_j}(B).
\end{align}
Since $\ratio_{\beta_j}(B)\to j_{1,1}^2/j_{0,1}^2>1$, Lemma \ref{thin} implies that $\diam D_j$ is uniformly bounded. By the Blaschke selection theorem, after translations and passage to a subsequence, $\ov{D_j}$ converges in the Hausdorff metric to a compact convex set. By continuity of area under Hausdorff convergence of convex bodies, the limit has area $\pi$ and hence nonempty interior. We denote its interior by $D_\infty$. Letting $j\to\infty$ in \eqref{contra} and using Lemma \ref{compact}, we obtain
\begin{align*}
 \frac{\lambda_2^D(D_\infty)}{\lambda_1^D(D_\infty)}
 \geq\frac{\lambda_2^D(B)}{\lambda_1^D(B)}.
\end{align*}
It follows from the equality case of the Payne--P\'olya--Weinberger inequality \cite{AB92} that $D_\infty$ is a disk. By a translation, we may assume that $D_\infty=B$.

We now make a dilation so that the first Robin eigenvalues of the two domains coincide. For simplicity, we omit the subscript $j$ and set
\begin{align*}
 a=\lambda_1^\beta(B),\qquad b=\lambda_2^\beta(B),\qquad
 s=\left(\frac{\lambda_1^\beta(D)}a\right)^{1/2}.
\end{align*}
Since $D$ converges to $B$ and $\beta\to+\infty$, it follows from Lemma~\ref{compact} that $s\to1$. Let
\begin{align*}
 q=\beta^{-1},\qquad p=sq,\qquad \Omega=sD.
\end{align*}
Then $|\Omega|=\pi s^2$. Moreover, taking $t=s$ in \eqref{scale} and noting that $s/p=\beta$, we have
\begin{align*}
 \lambda_k^{1/p}(\Omega)=s^{-2}\lambda_k^\beta(D),\qquad k=1,2.
\end{align*}
Combining this with the definition of $s$ and \eqref{contra}, we obtain
\begin{align}\label{match}
 \lambda_1^{1/p}(\Omega)=a,\qquad
 \lambda_2^{1/p}(\Omega)\geq b.
\end{align}
Note that the Robin parameters on $\Omega$ and $B$ are $1/p$ and $1/q$, respectively. In Section~\ref{sect5}, we shall use the area constraint to estimate the terms involving $p-q$.

Our aim is to prove $\lambda_2^{1/p}(\Omega)<b$, which contradicts \eqref{match}. In what follows, $c$ and $C$ denote positive constants independent of $j$ and may vary from line to line. All local estimates hold for sufficiently large indices without any restriction on the relative rates of convergence of the domains and the parameters.

\section{The first two Robin eigenvalues on the disk}\label{sect3}
In this section, we first study the radial functions associated with the first two Robin eigenvalues on the unit disk. We then construct trial functions for $\lambda_2^{1/p}(\Omega)$ by using the method of Ashbaugh and Benguria \cite{AB92}.

Let $\phi$ be a positive first eigenfunction on $B$ for the Robin parameter $1/q$. By simplicity, $\phi$ is radial. We first verify that, for $q$ sufficiently small, the second eigenvalue $b$ corresponds to the angular mode of degree one. Let $\mu(q)$ be the minimum of the Robin quotient on functions of the form $f(r)\cos\theta$. By separation of variables the minimum is attained by $\psi(r)\cos\theta$, where $\psi$ can be chosen positive on $(0,1]$, and $\psi(r)\sin\theta$ is an independent eigenfunction for $\mu(q)$. Both are orthogonal to $\phi$. Taking $J_1(j_{1,1}r)\cos\theta$ as a trial function yields
\begin{align*}
 \lambda_2^{1/q}(B)\leq\mu(q)\leq j_{1,1}^2 .
\end{align*}
On the other hand, Lemma~\ref{compact} applied to the fixed disk gives $\lambda_4^{1/q}(B)\to\lambda_4^D(B)>j_{1,1}^2$. If $\mu(q)>\lambda_2^{1/q}(B)$, counting multiplicities would give $\lambda_4^{1/q}(B)\leq\mu(q)$, a contradiction for small $q$. Thus $\mu(q)=b$.

By separation of variables, $\phi$ and $\psi$ are constant multiples of $J_0(\sqrt a\,r)$ and $J_1(\sqrt b\,r)$, respectively, and satisfy
\begin{align}\label{odes}
 \phi''+\frac1r\phi'+a\phi=0,\qquad
 \psi''+\frac1r\psi'+\left(b-\frac1{r^2}\right)\psi=0.
\end{align}
Normalizing $\phi$ and $\psi$ so that $\phi'(1)=\psi'(1)=-1$, we deduce from the Robin boundary condition that $\phi(1)=\psi(1)=q$. We extend $\phi$ to $[0,1+\eta_0]$ for some fixed $\eta_0>0$ by solving the first equation in \eqref{odes} beyond $1$. For simplicity, we set
\begin{align*}
 g(r)=\begin{cases}\psi(r)/\phi(r),&r\leq1,\\1,&r>1,\end{cases}
 \qquad H=g'^2+r^{-2}g^2-(b-a)g^2,\qquad K=b-a-1.
\end{align*}
In particular $K\to j_{1,1}^2-j_{0,1}^2-1>0$. We use a subscript $0$ for the corresponding Dirichlet functions, normalized by $\phi_0'(1)=\psi_0'(1)=-1$. The quotient $g_0=\psi_0/\phi_0$ on $[0,1)$ extends continuously to $g_0(1)=1$ and is set equal to one for $r>1$. At $r=0$, the quotients $g(r)/r$ and $g_0(r)/r$ are understood by continuity.

\begin{lemma}\label{radial}
We have $g\to g_0$ in $C^1([0,1])$ and $H\to H_0$ uniformly on $[0,1]$. For $|t|$ small, uniformly in $q$,
\begin{align*}
 \phi(1+t)=q-t+O(t^2),\qquad H(1+t)=-K+O(|t|).
\end{align*}
There is a regular radial solution of $(-\Delta-a)W=H\phi$, with $W(1)=W'(1)=0$, satisfying
\begin{align}\label{West}
 |W(1+t)|\leq C(q+|t|)t^2,\qquad
 W'(1+t)=Kqt+O(t^2).
\end{align}
\end{lemma}
\begin{proof}
Since $\sqrt a\to j_{0,1}$ and $\sqrt b\to j_{1,1}$, the simplicity of these Bessel zeros and the derivative normalization give
\begin{align*}
 \phi(r)=-\frac{J_0(\sqrt a\,r)}{\sqrt a\,J_0'(\sqrt a)},\qquad
 \psi(r)=-\frac{J_1(\sqrt b\,r)}{\sqrt b\,J_1'(\sqrt b)}.
\end{align*}
In particular the denominators stay bounded away from zero. Therefore $\phi$ and $\psi$ converge smoothly on $[0,1]$, and their quotient converges smoothly on compact subintervals of $[0,1)$. At the origin $g(r)/r$ converges uniformly on a fixed small interval by the same expansions. Near $1$ the equations and the data give uniform bounds on the derivatives of both factors and $\phi(1-t),\psi(1-t)\asymp q+t$ for small $t\geq0$. Multiplying the second equation in \eqref{odes} by $r\phi$ and the first one by $r\psi$, and subtracting, we obtain
\begin{align*}
 \big(r(\phi\psi'-\psi\phi')\big)'=-\left(b-a-\frac1{r^2}\right)r\phi\psi.
\end{align*}
Note that $\phi\psi'-\psi\phi'=\phi^2g'$ and $g'(1)=0$. Integrating the above equality over $[r,1]$, we have
\begin{align*}
 r\phi^2g'=\int_r^1(b-a-x^{-2})x\phi(x)\psi(x)\,dx.
\end{align*}
For $r=1-t$ the absolute value of the integral is at most $Ct(q+t)^2$, whereas $r\phi(r)^2\geq c(q+t)^2$. Hence $|g'(1-t)|\leq Ct$ and $|g(1-t)-1|\leq Ct^2$. Passing to the limit at fixed $t>0$ gives the same bounds for $g_0$, which extends to $1$ with $g_0(1)=1$ and $g_0'(1)=0$. These estimates control the two functions and their derivatives on an arbitrarily small fixed neighborhood of $1$, uniformly in $q$. This proves the convergence and the estimate for $H$, including the exterior where $g=1$.

We next construct the auxiliary function $W$. Substituting $\psi=g\phi$ into the second equation in \eqref{odes} and eliminating $\phi''$ by the first one, we obtain
\begin{align*}
 g''+\left(\frac1r+2\frac{\phi'}{\phi}\right)g'
       +(b-a-r^{-2})g=0 .
\end{align*}
Using this equality and $-\Delta\phi=a\phi$, we compute
\begin{align*}
 (-\Delta-a)(\phi g^2)
 &=-2\phi g'^2-2\phi g\left(g''+\left(\frac1r+2\frac{\phi'}{\phi}\right)g'\right)\\
 &=-2\phi\left(g'^2+\frac{g^2}{r^2}-(b-a)g^2\right)=-2H\phi .
\end{align*}
It follows that $(-\Delta-a)W=H\phi$ in $B$ if we let
\begin{align*}
 W(r)=\tfrac12\phi(r)\big(1-g(r)^2\big),\qquad 0\leq r\leq1.
\end{align*}
Since $g(1)=1$ and $g'(1)=0$, both Cauchy data vanish at $1$. Extend $W$ outside by its inhomogeneous equation with zero Cauchy data at $1$. There $H=r^{-2}-(b-a)$. Since $H$ is continuous at $1$, the two definitions give a $C^2$ function across the unit circle. For $0<d<1/4$ sufficiently small, put $N(d)=\sup_{|t|\leq d}|W'(1+t)|$. We have $|W(1+t)|\leq dN(d)$ for $|t|\leq d$. Integrating $(rW')'=-r(aW+H\phi)$ from $1$ to $1+t$ gives
\begin{align*}
 N(d)\leq Cd^2 N(d)+Cd(q+d).
\end{align*}
Thus $N(d)\leq 2Cd(q+d)$ after decreasing $d$ if necessary. The equation for $W$ now gives $W''(1+t)=Kq+O(|t|)$, proving \eqref{West}. Finally,
\begin{align*}
 \int_B H\phi^2\,dx
 =\int_{\p B}(W\p_\nu\phi-\phi\p_\nu W)\,d\sigma=0.
\end{align*}
\end{proof}

Let $u$ be the positive first eigenfunction on $\Omega$ with Robin parameter $1/p$, normalized by $\int_\Omega u^2\,dx=1$. We claim that, after a translation tending to zero, we have
\begin{align}\label{ortho}
 \int_\Omega g(r)\frac{x_i}{r}u^2\,dx=0,\qquad i=1,2.
\end{align}
To prove this claim, let
\begin{align*}
 G(t)=\int_0^t g(r)\,dr,\qquad F(z)=\int_\Omega G(|x-z|)u(x)^2\,dx.
\end{align*}
Since $g=1$ on $[1,\infty)$, $F(z)\to+\infty$ as $|z|\to\infty$. Let $z_j$ be a minimum point of $F$, where we have restored the index of the sequence. By convexity, the projection of a point outside $\ov\Omega$ onto $\ov\Omega$ decreases its distance to each point of $\Omega$. Thus $z_j\in\ov\Omega$. Since $g(0)=0$, differentiating $F$ at $z_j$ gives \eqref{ortho} with $z_j$ as the origin.

We next show that $z_j\to0$. Let $u_0$ be the positive normalized first Dirichlet eigenfunction on $B$ and $G_0(t)=\int_0^t g_0(r)\,dr$. By Lemmas~\ref{compact} and \ref{radial}, $F$ converges locally uniformly to
\begin{align*}
 F_0(z)=\int_B G_0(|x-z|)u_0(x)^2\,dx.
\end{align*}
Indeed, the zero extensions satisfy $\|u^2-u_0^2\|_1\leq2\|u-u_0\|_2\to0$, and $G\to G_0$ uniformly on bounded intervals. By \cite[Lemma 4.1]{BL}, $g_0$ is increasing on $(0,1)$ and is constant thereafter. Hence $G_0$ is convex and strictly increasing. For distinct $z_1,z_2$, the triangle inequality for $x-z_1$ and $x-z_2$ is strict off the line through $z_1,z_2$. It follows by integration that $F_0$ is strictly convex. By rotational symmetry its unique minimum is at the origin. Since the points $z_j$ remain bounded, every limit point minimizes $F_0$, proving the claim.

Translating $\Omega$ by $-z_j$ leaves \eqref{match} and the area unchanged. Since $z_j\to0$, the translated domains still converge to $B$ in the Hausdorff metric. By the support function comparison in the proof of Lemma~\ref{compact}, we have $B_{1-\eta}\subset\Omega\subset B_{1+\eta}$ for some $\eta=\eta_j\to0$. From now on $R(\theta)=1+h(\theta)$ denotes the radial function of the dilated domain $\Omega$ about the chosen center. At almost every boundary point the supporting line has distance at least $1-\eta$ from the origin. Thus
\begin{align*}
 1-\eta\leq x\cdot\nu=\frac{R^2}{\sqrt{R^2+h'^2}},\qquad
 h'^2\leq R^2\left(\frac{R^2}{(1-\eta)^2}-1\right)\leq C\eta .
\end{align*}
Since $\|h\|_\infty\leq\eta$, we obtain
\begin{align}\label{small}
 \tau=q+\norm{h}_{W^{1,\infty}(\mathbb S^1)}\longrightarrow0 .
\end{align}

Put $P_i(x)=g(r)x_i/r$, with the continuous value zero at the origin. Lemma~\ref{radial} and the behavior of $g$ at zero imply that $P_i$ is Lipschitz. By \eqref{ortho}, we have $\int_\Omega (P_i u)u\,dx=0$. Taking $P_i^2u$ as a test function in the weak formulation of the equation for $u$, we get
\begin{align*}
 a\int_\Omega P_i^2u^2\,dx
 &=\int_\Omega P_i^2|\nabla u|^2\,dx+
 2\int_\Omega P_i u\nabla P_i\cdot\nabla u\,dx
 +\frac1p\int_{\p\Omega}P_i^2u^2\,d\sigma .
\end{align*}
Using $P_i u$ as a trial function in \eqref{minmax} and substituting the preceding identity into its Rayleigh quotient, we obtain
\begin{align*}
 \lambda_2^{1/p}(\Omega)\int_\Omega P_i^2u^2\,dx
 &\leq\int_\Omega|\nabla(P_i u)|^2\,dx
     +\frac1p\int_{\p\Omega}P_i^2u^2\,d\sigma\\
 &=a\int_\Omega P_i^2u^2\,dx+\int_\Omega|\nabla P_i|^2u^2\,dx .
\end{align*}
Subtracting the first term on the right hand side from both sides, we have
\begin{align*}
 (\lambda_2^{1/p}(\Omega)-a)\int_\Omega P_i^2u^2
 \leq\int_\Omega|\nabla P_i|^2u^2.
\end{align*}
On the other hand, writing $P_1=g(r)\cos\theta$ and $P_2=g(r)\sin\theta$, a direct computation gives
\begin{align*}
 \sum_{i=1}^2 P_i^2=g^2,\qquad
 \sum_{i=1}^2|\nabla P_i|^2=g'^2+\frac{g^2}{r^2}.
\end{align*}
Summing the preceding inequality over $i=1,2$ and using the definition of $H$, we obtain
\begin{align}\label{comparison}
 (\lambda_2^{1/p}(\Omega)-b)\int_\Omega g^2 u^2\leq\int_\Omega H u^2 .
\end{align}
Thus it suffices to show that $\int_\Omega H u^2<0$ for all sufficiently large indices. On the disk the corresponding integral is zero by Lemma~\ref{radial}.

In order to compare the two integrals, we multiply $u$ by a positive constant so that $u(0)=\phi(0)$. Clearly, both \eqref{ortho} and \eqref{comparison} still hold. Let $e=u-\phi$. Since $\lambda_1^{1/p}(\Omega)=a$ by \eqref{match}, subtracting the equations satisfied by $u$ and $\phi$ gives
\begin{align}\label{error}
 \begin{cases}
 (-\Delta-a)e=0 & \text{in }\Omega,\\
 e+p\p_\nu e=S:=-\phi-p\p_\nu\phi & \text{on }\bd,
 \end{cases}
 \qquad e(0)=0.
\end{align}
We shall use the following weak form of \eqref{error}. For any $\xi\in H^1(\Omega)$,
\begin{align}\label{greenweak}
 \int_\Omega(\nabla e\cdot\nabla\xi-ae\xi)\,dx
 =\frac1p\int_{\p\Omega}(S-e)\xi\,d\sigma .
\end{align}
Indeed, subtract the identity for the smooth function $\phi$ from the weak Robin equation for $u$. Thus $(S-e)/p$ represents the weak normal derivative $\p_\nu e$ in $L^2(\p\Omega)$ for each $p>0$. All boundary values of $H^1$ functions below are traces. We shall use \eqref{greenweak} without assuming a uniform bound for $\p_\nu e$ as $p\to0$.

\begin{lemma}\label{interior}
There exists an absolute constant $c>0$ such that, for all sufficiently large $j$,
$\int_\Omega He^2\leq-c\int_\Omega e^2$.
\end{lemma}
\begin{proof}
Let $\rho=\min\{1,\min_\theta R(\theta)\}$. By \eqref{error}, the Fourier expansion of $e$ in $B_\rho$ is given by
\begin{align*}
 e(r,\theta)=\sum_{m=1}^\infty f_m(r)(A_m\cos m\theta+B_m\sin m\theta),
 \qquad f_m(r)=J_m(\sqrt a\,r).
\end{align*}
Indeed, regularity at the origin excludes the singular Bessel solutions, and $e(0)=0$ implies that the coefficient of $J_0(\sqrt a\,r)$ vanishes. Since $\sqrt a\to j_{0,1}<j_{1,1}\leq j_{m,1}$, these factors are positive on $(0,\rho]$ for small $q$. For $m>1$,
\begin{align*}
 [r(f_m'f_1-f_m f_1')]'=(m^2-1)f_m f_1/r>0.
\end{align*}
The expression in square brackets vanishes at $0$ by the expansions of the Bessel functions. Dividing it by $rf_1^2$ gives $(f_m/f_1)'>0$ on $(0,\rho]$. By \cite[Lemma 4.1]{BL} with zero potential, $g_0$ increases strictly and $g_0^{\prime\,2}+g_0^2/r^2$ decreases. Hence $H_0$ is strictly decreasing on $(0,1)$. Applying the integral form of Chebyshev's inequality to $H_0$ and $(f_m/f_1)^2$ with respect to the measure $f_1^2r\,dr$, we obtain
\begin{align*}
 \frac{\int_0^\rho H_0 f_m^2r\,dr}{\int_0^\rho f_m^2r\,dr}
 \leq\frac{\int_0^\rho H_0 f_1^2r\,dr}{\int_0^\rho f_1^2r\,dr}.
\end{align*}
For $m=1$ the two sides coincide. Thus it suffices to estimate the right hand side, which is independent of $m$. We claim that its limit is strictly negative. In fact, since $\rho\to1$ and $\sqrt a\to j_{0,1}$, it suffices to prove that
\begin{align*}
 \int_0^1 H_0(r)J_1(j_{0,1}r)^2r\,dr<0.
\end{align*}
Letting $q\to0$ in $\int_BH\phi^2\,dx=0$ and using Lemma~\ref{radial}, we have $\int_0^1H_0\phi_0^2r\,dr=0$. Moreover, applying the preceding Wronskian identity to the modes of degrees one and zero with the same eigenvalue $j_{0,1}^2$, we see that $J_1(j_{0,1}r)/\phi_0(r)$ is strictly increasing in $(0,1)$. Set $d\mu(r)=\phi_0(r)^2r\,dr$ and $F(r)=J_1(j_{0,1}r)^2/\phi_0(r)^2$. Although $F$ is unbounded at $1$, it belongs to $L^1(d\mu)$, since $F\,d\mu=J_1(j_{0,1}r)^2r\,dr$. Also $H_0$ is bounded. Thus the double integral below is absolutely convergent. Since $H_0$ is strictly decreasing and $F$ is strictly increasing, we have
\begin{align*}
 0&>\int_0^1\int_0^1(H_0(r)-H_0(t))(F(r)-F(t))\,d\mu(r)d\mu(t)\\
 &=2\int_0^1d\mu\int_0^1 H_0 F\,d\mu
 -2\int_0^1H_0\,d\mu\int_0^1 F\,d\mu\\
 &=2\int_0^1d\mu\int_0^1 H_0(r)J_1(j_{0,1}r)^2r\,dr .
\end{align*}
Denote the limit of the quotient for $m=1$ by $-3c_1$, where $c_1>0$. For all sufficiently large $j$, this quotient is at most $-2c_1$ and, by Lemma~\ref{radial}, $\|H-H_0\|_{L^\infty([0,1])}\leq c_1$. Combining these two estimates with the preceding comparison of the quotients, we obtain
\begin{align*}
 \int_0^\rho H f_m^2r\,dr\leq-c_1\int_0^\rho f_m^2r\,dr,\qquad m\geq1.
\end{align*}
Multiplying by $\pi(A_m^2+B_m^2)$ and summing, we obtain $\int_{B_\rho}He^2\leq-c_1\int_{B_\rho}e^2$ by Parseval's identity. On $\Omega\setminus B_\rho$, $|r-1|\leq\|h\|_\infty$. Thus Lemma~\ref{radial} and the positive lower bound for $K$ give $H\leq-c_2$ there for some $c_2>0$. The conclusion follows with $c=\min\{c_1,c_2\}$.
\end{proof}

\section{Estimates for the difference of the first eigenfunctions}\label{sect4}
In this section, we estimate the boundary integrals which arise in comparing $\int_\Omega Hu^2\,dx$ with $\int_BH\phi^2\,dx$. Recall that $R(\theta)=1+h(\theta)$ and $q=\beta^{-1}$. By \eqref{small}, both $\|h\|_{W^{1,\infty}}$ and $q$ tend to zero. Since we have no estimate of one in terms of the other, we shall use two different extensions of boundary functions into $\Omega$.

In this section and the next, we write $\int f$ for $\int_0^{2\pi}f(\theta)\,d\theta$ and denote $e(R(\theta),\theta)$ by $e$ in such integrals. Let
\begin{align*}
 D_\theta=(R^2+h'^2)^{1/2},\qquad d\sigma=D_\theta\,d\theta,\qquad
 \delta=p-q=q(s-1).
\end{align*}
Comparing the two expressions $|\Omega|=\pi s^2$ and $|\Omega|=\frac12\int_0^{2\pi}(1+h)^2\,d\theta$ for the area of $\Omega$ and using the Cauchy--Schwarz inequality, we obtain
\begin{align}\label{area}
 \pi(s^2-1)=\int h+\tfrac12\int h^2,\qquad
 |\delta|\leq Cq\norm{h}_2,\qquad |s-1|\leq C\tau.
\end{align}
In order to estimate the boundary integrals in terms of $e$ and $h'$, we introduce the quantity
\begin{align}\label{energy}
 \E=\int_\Omega e^2+q\int_{\bd}e^2\ds
      +q^2\int_\Omega|\nabla e|^2+q^3\int h'^2.
\end{align}
Fix a smooth radial cutoff $0\leq\zeta\leq1$ equal to one for $r\geq3/4$ and zero for $r\leq1/2$, and put $w=\zeta h$.
\begin{lemma}\label{weighted}
With absolute constants, for all sufficiently small $\tau$,
\begin{align}\label{basic}
   q\int h^2&\leq C\E,  
\end{align}
and
\begin{align}\label{cubic}
   \int |h|^3+\int |h|e^2+\int h^2|e|&\leq C\tau\E,  
\end{align}
and
\begin{align}\label{weightedgrad}
 \int_\Omega w^2|\nabla e|^2&\leq C\tau^2\E.
\end{align}
\end{lemma}
\begin{proof}
We first prove \eqref{basic}. To this end, set $v=-\phi(R)-q\phi'(R)$. The function $r\mapsto-\phi(r)-q\phi'(r)$ vanishes at $1$ and has derivative $1-q+aq^2$ there. Its second derivative is uniformly bounded near $1$. Also, since $\p_\nu\phi=\phi'(R)R/D_\theta$, we have
\begin{align*}
 S-v=-\delta\phi'(R)\frac R{D_\theta}
      +q\phi'(R)\frac{h'^2}{D_\theta(D_\theta+R)} .
\end{align*}
Thus, applying Taylor's formula at $r=1$ and noting that $R'=h'$, we obtain
\begin{align}\label{residual}
 |v-h|\leq C\tau|h|,\quad |v'|\leq C|h'|,\quad
 |S-v|\leq C(|\delta|+qh'^2).
\end{align}
Choose a smooth cutoff $\chi$ on $[0,\infty)$, equal to one at zero and vanishing on $[1,\infty)$. First extend $h$ by $Y=h\chi((R-r)/q)$. Note that with $t=(R-r)/q$ we have
\begin{align*}
 Y_r=-\frac{h}{q}\chi'(t),\qquad
 Y_\theta=h'\chi(t)+\frac{hh'}{q}\chi'(t).
\end{align*}
Since $Y$ vanishes for $r\leq R-q$ and $R-q\geq1/2$ for sufficiently large $j$, integrating first with respect to $r$ and using $\|h'\|_\infty\leq\tau$ gives
\begin{align*}
 \int_\Omega Y^2\leq Cq\int h^2,\qquad
 \int_\Omega|\nabla Y|^2\leq C\left(q^{-1}\int h^2+q\int h'^2\right).
\end{align*}
For each fixed $q>0$, $Y$ belongs to $H^1(\Omega)$ and has trace $h$. By the preceding estimates, $q^2\|\nabla Y\|_2^2\leq C(q\int h^2+\E)$, since $q^3\int h'^2\leq\E$. Using \eqref{greenweak} with $\xi=Y$, $p\leq 2q$ and Young's inequality, we obtain for each $\gamma>0$,
\begin{align*}
 qp\left|\int_{\bd} h\p_\nu e\ds\right|
 \leq qp\left(\norm{\nabla Y}_2\norm{\nabla e}_2
       +a\norm{Y}_2\norm{e}_2\right)
 \leq \gamma q\int h^2+C_\gamma\E .
\end{align*}
Here we used $q\|\nabla e\|_2\leq\sqrt{\E}$ and $\|e\|_2\leq\sqrt{\E}$ in $\Omega$. Similarly, since $D_\theta$ is uniformly bounded, the inequality $q\int_{\bd}e^2\ds\leq\E$ gives
\begin{align*}
 q\left|\int_{\bd}he\ds\right|
 \leq C\left(q\int h^2\right)^{1/2}\sqrt{\E}
 \leq\gamma q\int h^2+C_\gamma\E .
\end{align*} For the remaining term we use
\begin{align*}
 q^2\int |h|h'^2
 \leq\|h'\|_\infty\left(q\int h^2\right)^{1/2}
                   \left(q^3\int h'^2\right)^{1/2}
\end{align*}
and
\begin{align*}
    q|\delta|\int|h|&\leq Cq^2\int h^2 .
\end{align*}
The second inequality follows from \eqref{area}. Since $D_\theta=1+O(\tau)$, \eqref{residual} yields
\begin{align*}
 q\left|\int_{\bd}h(S-h)\ds\right|
 \leq C\tau q\int h^2+Cq^2\int |h|h'^2
 \leq C\tau\left(q\int h^2+\E\right).
\end{align*}
Since $S=e+p\p_\nu e$, combining the above inequalities gives
\begin{align*}
 (1-C\tau)q\int h^2
 &\leq q\int_{\p\Omega}h^2\,d\sigma\\
 &=q\int_{\p\Omega}he\,d\sigma+qp\int_{\p\Omega}h\p_\nu e\,d\sigma
   -q\int_{\p\Omega}h(S-h)\,d\sigma\\
 &\leq (2\gamma+C\tau)q\int h^2+C_\gamma\E .
\end{align*}
Taking $\gamma=1/8$ and then $\tau$ sufficiently small, we obtain \eqref{basic}.

We next prove \eqref{cubic} and \eqref{weightedgrad}. In the proof of \eqref{basic} we extended $h$ into a layer of thickness $q$. To estimate $\int |h|^3$, we shall extend $v$ into a layer whose thickness also depends on $|h|$. Fix $\kappa=1/8$ and set
\begin{align*}
 \ell(\theta)=\kappa\left(q+\frac{|h(\theta)|}{\tau}\right),\qquad
 U=\{(r,\theta):R(\theta)-\ell(\theta)<r<R(\theta)\}.
\end{align*}
Since $R-\ell\geq 1-\tau-\kappa(q+1)>3/4$ for small $\tau$, we have $w=h$ throughout $U$. We have $\ell\geq\kappa q$, $|h|/\ell\leq \tau/\kappa$ and $|\ell'|\leq\kappa$ almost everywhere. Let
\begin{align*}
 V=v\chi((R-r)/\ell),\quad X=\int |h|^3,\quad
 A=\int_\Omega w^2|\nabla e|^2+q^{-1}\int_{\bd}h^2(e-v)^2\ds.
\end{align*}
To estimate the gradient of $V$, let $t=(R-r)/\ell$. Differentiating with respect to $r$ and $\theta$, respectively, we have in $U$
\begin{align*}
 \p_r t=-1/\ell,\qquad \p_\theta t=(h'-t\ell')/\ell.
\end{align*}
Consequently $|\nabla t|\leq C/\ell$. From \eqref{residual} and $|h|/\ell\leq\tau/\kappa$ we obtain
\begin{align*}
 |V|\leq C|h|,\qquad |\nabla V|\leq C(|h'|+|h|/\ell)\leq C\tau.
\end{align*}
These bounds also hold across the zero set of $h$, since $\ell$ is Lipschitz and $\ell\geq\kappa q>0$. Define
\begin{align*}
 L=\int \ell h^2=\kappa\left(q\int h^2+X/\tau\right)
 \leq C(\E+X/\tau).
\end{align*}
Since $V$ vanishes outside $U$ and $w=h$ in $U$, integrating first with respect to $r$ over $(R-\ell,R)$ gives
\begin{align*}
 \int_\Omega w^2|\nabla V|^2\leq C\tau^2 L,\qquad
 \int_\Omega V^2\leq C L .
\end{align*}
Since $w,V\in W^{1,\infty}(\Omega)$, the function $w^2(e-V)$ belongs to $H^1(\Omega)$ and has trace $h^2(e-v)$. Taking it as $\xi$ in \eqref{greenweak} gives
\begin{align*}
 &\int_\Omega w^2|\nabla e|^2+p^{-1}\int_{\bd}h^2(e-v)^2\ds\\
 =\quad &\int_\Omega w^2\nabla e\cdot\nabla V
 -2\int_\Omega w(e-V)\nabla w\cdot\nabla e\\
 &+a\int_\Omega w^2e(e-V)
       +p^{-1}\int_{\bd}h^2(S-v)(e-v)\ds .
\end{align*}
We estimate the terms on the right hand side separately. Applying the Cauchy--Schwarz inequality and then Young's inequality to the first two terms, we obtain
\begin{align*}
 &\left|\int_\Omega w^2\nabla e\cdot\nabla V
 -2\int_\Omega w(e-V)\nabla w\cdot\nabla e\right|\\
 \le \quad & \frac12\int_\Omega w^2|\nabla e|^2
 +C\int_\Omega w^2|\nabla V|^2
 +C\int_\Omega |\nabla w|^2(e^2+V^2)\\
 \le \quad &\frac12\int_\Omega w^2|\nabla e|^2+C\tau^2(\E+L),
\end{align*}
where we used the preceding estimates for $V$ and the fact that $\|w\|_{W^{1,\infty}}\leq C\tau$ in the last inequality. Similarly, since $a$ is bounded, we have
\begin{align*}
\left|a\int_\Omega w^2e(e-V)\right|
 \le C\tau^2\int_\Omega(e^2+V^2)\leq C\tau^2(\E+L).
\end{align*}
As for the boundary integral, using \eqref{residual} and $p/q\to1$, we obtain
\begin{align*}
 \frac1p\int_{\p\Omega}h^2(S-v)(e-v)\,d\sigma
 &\leq\frac1{2p}\int_{\p\Omega}h^2(e-v)^2\,d\sigma\\
 &\quad+Cq^{-1}\delta^2\int h^2+Cq\int h^2h'^4 .
\end{align*}
Recall that $\delta=q(s-1)$. Hence it follows from \eqref{area} and \eqref{basic} that
\begin{align*}
 q^{-1}\delta^2\int h^2+q\int h^2h'^4
 &\leq C\left(|s-1|^2+\|h'\|_\infty^4\right)q\int h^2
 \leq C\tau^2\E .
\end{align*}
Substituting these estimates into the identity obtained by taking $w^2(e-V)$ as a test function and collecting the terms on the left hand side, we get
\begin{align*}
 \frac12\int_\Omega w^2|\nabla e|^2+
 \frac1{2p}\int_{\p\Omega}h^2(e-v)^2\,d\sigma
 \leq C\tau^2(\E+L).
\end{align*}
Since $p\leq2q$ for sufficiently large $j$ and $L\leq C(\E+X/\tau)$, we deduce from the definition of $A$ that
\begin{align}\label{A}
 A\leq C\tau X+C\tau^2\E.
\end{align}

It remains to estimate $X$. The map $(t,\theta)\mapsto (\tfrac12+t(R(\theta)-\tfrac12),\theta)$ in polar coordinates is bi-Lipschitz from $(0,1)\times\mathbb S^1$ onto the part of $\Omega$ where $r>1/2$. By Sobolev slicing, for almost every $\theta$ the restriction of $e$ to this radial interval has an absolutely continuous representative with endpoint value equal to its trace. Applying the fundamental theorem of calculus to $\zeta^2e^2$ gives
\begin{align*}
 \int |h|e(R,\theta)^2\dt
 =\int_0^{2\pi}|h|\int_{1/2}^{R}
       \big(2\zeta\zeta'e^2+2\zeta^2 e\,\p_r e\big)\,dr\dt
 \leq C\tau\E+C\sqrt{\E A}.
\end{align*}
Here $r\geq 1/2$ in the integral and $|h|\zeta^2\leq C|w|$. Moreover, \eqref{basic} and $|v|\leq C|h|$ imply $q\int(e-v)^2\leq C\E$, so
\begin{align*}
 \int |h|(e-v)^2
 \leq \left(q^{-1}\int h^2(e-v)^2\right)^{1/2}
       \left(q\int(e-v)^2\right)^{1/2}\leq C\sqrt{A\E}.
\end{align*}
On the other hand, by \eqref{residual} we have $|h|\leq 2|v|$ for $\tau$ sufficiently small. Writing $v=e-(e-v)$ on $\p\Omega$ and combining the above two inequalities with \eqref{A}, we obtain
\begin{align*}
 X\leq 8\int |h|\big(e^2+(e-v)^2\big)
 \leq C\tau\E+C\sqrt{\tau X\E}
 \leq \tfrac12 X+C'\tau\E.
\end{align*}
It follows that $X\leq C\tau\E$. Substituting this into \eqref{A} gives $A\leq C\tau^2\E$, which proves \eqref{weightedgrad}. Returning to the estimate of $\int |h|e^2$, we have
\begin{align*}
 \int |h|e^2\leq C\tau\E+C\sqrt{\E A}\leq C\tau\E .
\end{align*}
Finally, applying the Cauchy--Schwarz inequality once more, we get
\begin{align*}
 \int h^2|e|\leq\left(\int |h|^3\right)^{1/2}
 \left(\int |h|e^2\right)^{1/2}\leq C\tau\E .
\end{align*}
This completes the proof of \eqref{cubic}.
\end{proof}

Recall from Lemma~\ref{radial} that $(-\Delta-a)W=H\phi$. Applying Green's formula to $W$ and $e$ will enable us to estimate the integral of $H\phi e$ over $\Omega$. For this purpose, we first estimate the boundary term containing $\p_\nu e$.

\begin{lemma}\label{flux}
The auxiliary function of Lemma~\ref{radial} satisfies
$\left|\int_{\bd}W\p_\nu e\ds\right|\leq C\tau\E$.
\end{lemma}
\begin{proof}
Let $\ell$ and $U$ be as in the proof of Lemma \ref{weighted}. We extend the boundary value of $W$ to $\Omega$ by setting
\begin{align*}
 Z(r,\theta)=W(R(\theta))\chi\left(\frac{R(\theta)-r}{\ell(\theta)}\right).
\end{align*}
By \eqref{West}, $|W'(R)|\leq C(q+|h|)|h|$. Differentiating the extension on $U$ and using the estimate for $\nabla t$ in the proof of Lemma~\ref{weighted}, we have
\begin{align*}
 |\nabla Z|&\leq C\big(|W'(R)||h'|+|W(R)|/\ell\big)\\
 &\leq C(q+|h|)|h|\big(|h'|+|h|/\ell\big).
\end{align*}
Since $|h|/\ell\leq \tau/\kappa$ and $|h'|\leq\tau$, we obtain
\begin{align*}
 |Z|\leq C(q+|h|)h^2,\qquad
 |\nabla Z|\leq C\tau(q+|h|)|h|.
\end{align*}
Since $\int \ell h^2\leq C\E$ by \eqref{basic} and \eqref{cubic}, and $|h|\leq\tau$, we obtain
\begin{align*}
 \int_U\frac{|\nabla Z|^2}{q^2+h^2}\leq C\tau^2\int\ell h^2\leq C\tau^2\E,\qquad
 \int_U Z^2\leq C\tau^4\int\ell h^2\leq C\tau^4\E .
\end{align*}
On the other hand, since $w=h$ on $U$, by \eqref{energy} and \eqref{weightedgrad},
\begin{align*}
 \int_U(q^2+h^2)|\nabla e|^2\,dx
 &\leq q^2\int_\Omega|\nabla e|^2\,dx
 +\int_\Omega w^2|\nabla e|^2\,dx\leq C\E .
\end{align*}
Since $Z$ has the same trace as $W$ and vanishes outside $U$, \eqref{greenweak} with $\xi=Z$ and the Cauchy--Schwarz inequality give
\begin{align*}
 \left|\int_{\p\Omega}W\p_\nu e\,d\sigma\right|
 &=\left|\int_U(\nabla Z\cdot\nabla e-aZe)\,dx\right|\\
 &\leq\left(\int_U\frac{|\nabla Z|^2}{q^2+h^2}\,dx\right)^{1/2}
 \left(\int_U(q^2+h^2)|\nabla e|^2\,dx\right)^{1/2}\\
 &\quad+a\norm{Z}_{L^2(U)}\norm{e}_{L^2(U)}\\
 &\leq C\tau\E+C\tau^2\E\leq C\tau\E,
\end{align*}
as required.
\end{proof}

\section{Proof of the main theorem}\label{sect5}
\begin{proof}[Proof of Theorem \ref{main}]
By \eqref{comparison}, it suffices to show that $\int_\Omega Hu^2\,dx<0$ for all sufficiently large $j$. For simplicity, let
\begin{align*}
 M_1=\int h,\qquad M_2=\int h^2,\qquad J=\int he,\qquad P=\int h'^2.
\end{align*}
In the following, $O(\tau\E)$ denotes a quantity whose absolute value is bounded from above by $C\tau\E$, where $C$ is independent of $j$.

Recall from Lemma~\ref{radial} and \eqref{error} that $(-\Delta-a)W=H\phi$ and $(-\Delta-a)e=0$ in $\Omega$. Multiplying the first equation by $e$ and the second one by $W$, subtracting and integrating over $\Omega$, we obtain
\begin{align*}
 \int_\Omega H\phi e\,dx
 &=\int_\Omega(W\Delta e-e\Delta W)\,dx\\
 &=\int_{\p\Omega}(W\p_\nu e-e\p_\nu W)\,d\sigma,
\end{align*}
where we used \eqref{greenweak} in the last equality. Since $u=\phi+e$ and $\int_BH\phi^2\,dx=0$, it follows that
\begin{align*}
 \int_\Omega Hu^2
 &=\int_\Omega He^2+\int_\Omega H\phi^2-\int_BH\phi^2\\
 &\quad+2\int_{\bd}(W\p_\nu e-e\p_\nu W)\ds .
\end{align*}
We first estimate the difference of the two integrals involving $\phi^2$. Using polar coordinates and recalling that $R=1+h$, we have
\begin{align*}
 \int_\Omega H\phi^2-\int_BH\phi^2
 =\int_0^{2\pi}\int_0^{h(\theta)}(1+t)H(1+t)\phi(1+t)^2\,dt\,d\theta.
\end{align*}
By Lemma~\ref{radial}, for $|t|$ sufficiently small,
\begin{align*}
 (1+t)H(1+t)\phi(1+t)^2
   =-Kq^2+2Kqt+O(q^2|t|+t^2).
\end{align*}
Substituting this into the preceding equality and integrating with respect to $t$, we obtain
\begin{align*}
 \int_\Omega H\phi^2-\int_BH\phi^2
 &=-Kq^2M_1+KqM_2+O\left(q^2M_2+\int |h|^3\right)\\
 &=-Kq^2M_1+KqM_2+O(\tau\E),
\end{align*}
where the last equality follows from \eqref{basic}, \eqref{cubic} and $q\leq\tau$.

We next estimate the boundary integrals. Since $W$ is radial, we have $\p_\nu W\,d\sigma=RW'(R)\,d\theta$. It follows from \eqref{West} that $RW'(R)=Kqh+O(h^2)$. Thus, using \eqref{cubic}, we obtain
\begin{align*}
 \int_{\p\Omega}e\p_\nu W\,d\sigma
 =KqJ+O\left(\int h^2|e|\right)=KqJ+O(\tau\E).
\end{align*}
Combining the above estimates with Lemma~\ref{flux}, we deduce that
\begin{align}\label{identity}
 \int_\Omega Hu^2=\int_\Omega He^2+
 K(-q^2M_1+qM_2-2qJ)+O(\tau\E).
\end{align}

In order to eliminate $M_1$ from \eqref{identity}, we shall use both the boundary condition of $u$ and the area identity \eqref{area}. In fact, since $-\Delta u=au$ and $-\Delta\phi=a\phi$ in $\Omega$, applying Green's formula and using $u+p\p_\nu u=0$ on $\p\Omega$, we have
\begin{align*}
 0&=p\int_\Omega(u\Delta\phi-\phi\Delta u)\,dx\\
 &=p\int_{\p\Omega}(u\p_\nu\phi-\phi\p_\nu u)\,d\sigma
 =\int_{\p\Omega}u(p\p_\nu\phi+\phi)\,d\sigma
 =-\int_{\p\Omega}uS\,d\sigma .
\end{align*}
Using $\p_\nu\phi=\phi'(R)R/D_\theta$ and $D_\theta-R=h'^2/(D_\theta+R)$, we get
\begin{align*}
 SD_\theta=-R[\phi(R)+p\phi'(R)]-\phi(R)\frac{h'^2}{D_\theta+R}.
\end{align*}
We keep the exact coefficient of the term linear in $h$. In fact, let
\begin{align*}
 F_p(r)=-r\big(\phi(r)+p\phi'(r)\big).
\end{align*}
Since $\phi(1)=q$, $\phi'(1)=-1$ and $\phi''(1)=1-aq$, we have
\begin{align*}
 F_p(1)=\delta,\qquad
 F_p'(1)=1+\delta-p(1-aq)=1-q+apq=:\alpha .
\end{align*}
The radial equation gives a uniform bound for $F_p''$ near $1$. Moreover,
\begin{align*}
 \left|\frac{\phi(R)}{D_\theta+R}-\frac q2\right|
 \leq C(|h|+q\tau).
\end{align*}
Consequently, expanding $F_p(1+h)$ at $1$ and substituting the above estimate into the expression for $SD_\theta$, we obtain
\begin{align}\label{arc}
 SD_\theta=\delta+\alpha h-\tfrac12 qh'^2+T,\qquad
 |T|\leq C\big(h^2+|h|h'^2+\tau qh'^2\big).
\end{align}
We retain the coefficient $\alpha$ until we have used the area identity \eqref{area}. Indeed, estimating $(\alpha-1)h$ in absolute value at this stage would introduce $q^3\int |h|$, for which \eqref{basic} alone does not give the required bound.

By \eqref{area}, \eqref{energy}, \eqref{basic} and the Cauchy--Schwarz inequality,
\begin{align*}
 q\int (h^2+|he|+e^2)\leq C\E,\qquad q^3P\leq\E,
\end{align*}
and
\begin{align*}
 q|\delta|\int(|h|+|e|)\leq Cq^2\norm{h}_2(\norm{h}_2+\norm{e}_2)\leq Cq\E,
\end{align*}
and
\begin{align*}
 q^2\int (|h|+|e|)h'^2
 \leq \norm{h'}_\infty
 \left(2q\int(h^2+e^2)\right)^{1/2}(q^3P)^{1/2}\leq C\tau\E .
\end{align*}
Here the norms in the second line are taken with respect to $d\theta$. We used $D_\theta=1+O(\tau)$ to pass from the boundary integral in \eqref{energy} to the integral with respect to $d\theta$. In particular, by \eqref{arc},
\begin{align*}
 q^2\int |T|&\leq Cq^2M_2+Cq^2\int|h|h'^2+C\tau q^3P\leq C\tau\E .
\end{align*}
Also, using \eqref{cubic} and $\|h'\|_\infty\leq\tau$, we obtain
\begin{align*}
 q\int (|h|+|e|)|T|
 &\leq Cq\int (|h|^3+h^2|e|)
 +C\tau^2q\int (h^2+|he|)\\
 &\quad+C\tau q^2\int(|h|+|e|)h'^2\leq C\tau\E .
\end{align*}
Since $|SD_\theta|\leq C(|h|+|\delta|+qh'^2)$, we further have
\begin{align*}
 q\int h^2|SD_\theta|\leq Cq\int |h|^3+C(|\delta|+q\tau^2)qM_2\leq C\tau\E .
\end{align*}
Recall that $u=\phi(R)+e=q-h+e+O(h^2)$ on $\p\Omega$. In view of the preceding estimates, we deduce from \eqref{arc} and $\int_{\p\Omega}uS\,d\sigma=0$ that
\begin{align*}
 0=q\int uSD_\theta=q\int(q-h+e)(\delta+\alpha h)-\frac{q^3}2\int h'^2+O(\tau\E).
\end{align*}
Expanding the first integral and using $q|\delta|\int(|h|+|e|)\leq Cq\E$, we obtain
\begin{align*}
 0=2\pi q^2\delta+\alpha q^2M_1-\alpha qM_2+\alpha qJ-\tfrac12 q^3P+O(\tau\E).
\end{align*}
Since $qM_2+q|J|\leq C\E$ and $|\alpha-1|\leq Cq$, this implies
\begin{align}\label{mean}
 \alpha q^2M_1-qM_2+qJ+2\pi q^2\delta-\tfrac12 q^3P=O(\tau\E).
\end{align}
On the other hand, $\delta=q(s-1)$ and \eqref{area} yield
\begin{align*}
 2\pi q^2\delta=\frac{2q^3}{s+1}M_1+\frac{q^3}{s+1}M_2.
\end{align*}
Substituting this identity into \eqref{mean} and collecting the terms containing $M_1$, we obtain
\begin{align*}
 \left(\alpha+\frac{2q}{s+1}\right)q^2M_1
 =qM_2-qJ+\frac{q^3}{2}P-\frac{q^3}{s+1}M_2+O(\tau\E).
\end{align*}
Now $\alpha+2q/(s+1)=1+O(q)$, so its reciprocal is also $1+O(q)$ for $q$ sufficiently small. Moreover, by \eqref{energy} and \eqref{basic},
\begin{align*}
 qM_2+q|J|+q^3P\leq C\E,\qquad
 \frac{q^3}{s+1}M_2\leq Cq^2\E .
\end{align*}
Dividing by $\alpha+2q/(s+1)$ and recalling that $q\leq\tau$, we deduce that
\begin{align*}
 q^2M_1=qM_2-qJ+\frac{q^3}{2}P+O(\tau\E).
\end{align*}
Consequently, the expression in parentheses in \eqref{identity} satisfies
\begin{align}\label{cancel}
 -q^2M_1+qM_2-2qJ=-qJ-\frac{q^3}{2}P+O(\tau\E).
\end{align}

It remains to express $qJ$ in terms of $e$ and its gradient. To this end, multiplying \eqref{arc} by $qe$ and integrating with respect to $\theta$ over $[0,2\pi]$, we find
\begin{align*}
 \left|q\int_{\p\Omega}eS\,d\sigma-qJ\right|
 &\leq q|\delta|\int |e|+|\alpha-1|q|J|\\
 &\quad+\frac{q^2}{2}\int |e|h'^2+q\int |eT|\leq C\tau\E .
\end{align*}
On the other hand, taking $\xi=e$ in \eqref{greenweak}, we have
\begin{align*}
 \int_{\p\Omega}eS\,d\sigma
 =\int_{\p\Omega}e^2\,d\sigma+p\int_\Omega|\nabla e|^2\,dx-ap\int_\Omega e^2\,dx .
\end{align*}
Substituting this equality into the preceding estimate and recalling that $p=sq$, we deduce that
\begin{align*}
 qJ&=q\int_{\bd}eS\ds+O(\tau\E)\\
 &=q\int_{\bd}e^2\ds+pq\int_\Omega|\nabla e|^2-apq\int_\Omega e^2+O(\tau\E)\\
 &=q\int_{\bd}e^2\ds+q^2\int_\Omega|\nabla e|^2+O(\tau\E).
\end{align*}
Here the last equality follows from \eqref{area}, \eqref{energy} and the estimate
\begin{align*}
 |pq-q^2|\int_\Omega|\nabla e|^2+apq\int_\Omega e^2
 \leq (|s-1|+Cq^2)\E\leq C\tau\E .
\end{align*}
Substituting the resulting expression for $qJ$ and \eqref{cancel} into \eqref{identity}, we get
\begin{align*}
 \int_\Omega Hu^2
 &=\int_\Omega He^2-Kq\int_{\bd}e^2\ds
 -Kq^2\int_\Omega|\nabla e|^2-\tfrac K2 q^3P+O(\tau\E)\\
 &\leq -(c-C\tau)\E .
\end{align*}
Indeed, if $c_0$ is the constant in Lemma~\ref{interior} and $K\geq K_0>0$, we can take $c=\min\{c_0,K_0/2\}$ by \eqref{energy}. Since $D$ is not a disk, $R$ cannot be constant and $P>0$. Hence $\E\geq q^3P>0$. By \eqref{small}, $C\tau<c/2$ for all sufficiently large $j$.

Combining the above inequality with \eqref{comparison}, we obtain
\begin{align*}
 \big(\lambda_2^{1/p}(\Omega)-b\big)\int_\Omega g^2u^2\,dx
 \leq \int_\Omega Hu^2\,dx<0.
\end{align*}
Since $g(r)>0$ for $r>0$ and $u>0$ in $\Omega$, we have $\lambda_2^{1/p}(\Omega)<b$, which contradicts \eqref{match}.

Thus there exists $\beta_*>0$ such that \eqref{ppw} holds strictly for every $\beta\geq\beta_*$ and every bounded convex domain of area $\pi$ other than a disk. Indeed, otherwise we could choose a counterexample to strict inequality with $\beta_j\geq j$ for each $j$, giving precisely the sequence excluded above. Finally, for any bounded convex domain $D$ with $|D|=\pi R^2$, by \eqref{scale} we have
\begin{align*}
 \frac{\lambda_2^\beta(D)}{\lambda_1^\beta(D)}
 =\frac{\lambda_2^{\beta R}(R^{-1}D)}{\lambda_1^{\beta R}(R^{-1}D)}
 \leq\frac{\lambda_2^{\beta R}(B)}{\lambda_1^{\beta R}(B)}
 =\frac{\lambda_2^\beta(B_R)}{\lambda_1^\beta(B_R)}
\end{align*}
whenever $\beta R\geq\beta_*$. Equality holds if and only if $R^{-1}D$ is a translate of $B$, i.e., $D$ is a disk. This completes the proof.
\end{proof}

\appendix
\section{The superlevel set condition near the disk}\label{example}
We use the notation of the introduction. We show that for each fixed positive Robin parameter there are smooth strictly convex domains of area $\pi$, arbitrarily close to the unit disk in $C^\infty$, for which $r_0<r_1$.

Fix $\beta>0$ and consider the domains $\Omega_\eps$ bounded by
\begin{align*}
 r=R_\eps(\theta)=\frac{1+\eps\cos4\theta}{\sqrt{1+\eps^2/2}}.
\end{align*}
Integrating $R_\eps^2/2$ over $[0,2\pi]$ gives $|\Omega_\eps|=\pi$. Moreover, since $R_\eps\to1$ in $C^2$, the numerator $R_\eps^2+2(R_\eps')^2-R_\eps R_\eps''$ of the curvature is positive for sufficiently small $|\eps|$. Thus $\Omega_\eps$ is strictly convex. Put $k^2=\lambda_1^\beta(B)$ and let $u_\eps$ be the positive first eigenfunction on $\Omega_\eps$ normalized by $u_\eps(0)=1$. Then $u_0=\varphi(r)=J_0(kr)$. Rotation through $\pi/4$ maps $\Omega_\eps$ onto $\Omega_{-\eps}$. Thus the first eigenvalue is even in $\eps$, and the smooth dependence justified below gives
\begin{align*}
 \lambda_1^\beta(\Omega_\eps)=k^2+O(\eps^2),\qquad r_1=1+O(\eps^2).
\end{align*}
For clarity, we justify the differentiation with respect to $\eps$. Choose a smooth function $\chi$ which vanishes for $r\leq1/2$ and equals one for $r\geq3/4$. For small $|\eps|$ the map
\begin{align*}
 \Phi_\eps(r,\theta)=\big(r+\chi(r)(R_\eps(\theta)-1),\theta\big)
\end{align*}
in polar coordinates is a smooth diffeomorphism from $\ov B$ onto $\ov{\Omega_\eps}$. Pulling the equation and boundary condition back to $B$, the linearization in the function and eigenvalue at $(\varphi,k^2)$, including the normalization, is
\begin{align*}
 (w,\mu)\longmapsto
 \big((-\Delta-k^2)w-\mu\varphi,\ \p_\nu w+\beta w,\ w(0)\big).
\end{align*}
For $0<\gamma<1$, this maps $C^{2,\gamma}(\ov B)\times\R$ isomorphically onto $C^{0,\gamma}(\ov B)\times C^{1,\gamma}(\p B)\times\R$. Indeed, given the data $(F,G,c)$, Green's identity determines $\mu$ by
\begin{align*}
 \mu\int_B\varphi^2\,dx=-\int_B F\varphi\,dx-\int_{\p B}G\varphi\,d\sigma .
\end{align*}
This is the compatibility condition for the Robin problem. The Fredholm alternative and boundary regularity then give $w$ up to a multiple of $\varphi$, which is fixed by $w(0)=c$. The implicit function theorem gives smooth dependence of the pulled-back eigenpair on $\eps$. The branch remains positive for small $|\eps|$ since $\min_{\ov B}\varphi>0$ for fixed $\beta$.

Let $\dot u$ and $X$ denote the derivatives at zero of $u_\eps\circ\Phi_\eps$ and $\Phi_\eps$, respectively, and put $v=\dot u-\nabla\varphi\cdot X$. In the interior, $v$ is the derivative with the space variable fixed. On $\p B$, $X=\cos(4\theta)\nu$, and the derivative of the unit normal is tangential, hence orthogonal to $\nabla\varphi$. Differentiating the equation and the Robin condition, and using the vanishing of the eigenvalue derivative, gives
\begin{align*}
 (-\Delta-k^2)v=0\quad\text{in } B,
\end{align*}
with $v(0)=0$ and $$v_r+\beta v=-(\varphi''(1)+\beta\varphi'(1))\cos4\theta \quad\text{on } \p B. $$
Set $f(r)=J_4(kr)/J_4(k)$ and $d=f'(1)$. Since $\varphi'(1)=-\beta\varphi(1)$, separation of variables gives
\begin{align*}
 v(r,\theta)=\frac{k^2+\beta^2-\beta}{d+\beta}\varphi(1)f(r)\cos4\theta.
\end{align*}
Since $R_\eps(\theta)=1+\eps\cos4\theta+O(\eps^2)$, the derivative of the boundary value at $\eps=0$ is $v(1,\theta)+\varphi'(1)\cos4\theta$. Substituting the expression for $v$ and using $\varphi'(1)=-\beta\varphi(1)$, we obtain
\begin{align*}
 u_\eps(R_\eps(\theta),\theta)
 =\varphi(1)+\eps A\cos4\theta+O(\eps^2),
\end{align*}
where
\begin{align*}
 A=\frac{k^2-\beta(1+d)}{d+\beta}\varphi(1)<0.
\end{align*}
Indeed, the constant function has Rayleigh quotient $2\beta$ and is not a Robin eigenfunction for $\beta>0$. Hence $k^2<2\beta$. Testing with the first Dirichlet eigenfunction likewise gives $k^2<j_{0,1}^2$, since its normal derivative does not vanish on $\p B$. Multiplying the equation for $f$ by $rf$ and integrating by parts, we obtain
\begin{align*}
 d=\int_0^1\left(rf'^2+\left(\frac{16}{r}-k^2r\right)f^2\right)dr
 >2\int_0^1ff'\,dr=1.
\end{align*}
Here we used $k^2<j_{0,1}^2<15$, so that $16/r-k^2r>1/r$ on $(0,1]$, together with $f(0)=0$ and $f(1)=1$. Combining $d>1$ with $k^2<2\beta$ proves that $A<0$. Taking the maximum over $\theta$ in the expansion of the boundary value, we therefore obtain
\begin{align*}
 M_\eps=\max_{\p\Omega_\eps}u_\eps
 =\varphi(1)+|\eps A|+O(\eps^2).
\end{align*}
Since $\varphi'(1)<0$, we may choose $\eta>0$ such that $\varphi'<0$ on $[1-2\eta,1]$. By the convergence of the pulled-back eigenfunctions, $u_\eps>M_\eps$ on $\ov{B_{1-\eta}}$ for small $|\eps|$, while $\p_r u_\eps$ is bounded above by a strictly negative constant for $1-\eta\leq r\leq R_\eps(\theta)$. Thus the level $M_\eps$ is attained exactly once on each ray, say at $r=R_\eps(\theta)-t_\eps(\theta)$. Applying the mean value theorem along this ray, we get $t_\eps(\theta)=O(|\eps|)$ uniformly in $\theta$. Hence Taylor's formula gives
\begin{align*}
 M_\eps-u_\eps(R_\eps(\theta),\theta)
 &=-t_\eps(\theta)\big(\varphi'(1)+O(|\eps|)\big)+O(t_\eps(\theta)^2)\\
 &=\beta\varphi(1)t_\eps(\theta)+O(\eps^2).
\end{align*}
Comparing this with the above expansions of $M_\eps$ and $u_\eps(R_\eps(\theta),\theta)$, we obtain
\begin{align*}
 t_\eps(\theta)=\frac{|\eps A|-\eps A\cos4\theta}{\beta\varphi(1)}+O(\eps^2).
\end{align*}
Since the superlevel set $\{u_\eps>M_\eps\}$ is given by $0\leq r<R_\eps(\theta)-t_\eps(\theta)$, integrating in polar coordinates and using $\int_0^{2\pi}\cos4\theta\,d\theta=0$, we have
\begin{align*}
 r_0^2=\frac1{2\pi}\int_0^{2\pi}(R_\eps-t_\eps)^2\,d\theta
 =1-\frac{2|\eps A|}{\beta\varphi(1)}+O(\eps^2).
\end{align*}
Taking the square root and recalling that $r_1=1+O(\eps^2)$, we conclude that $r_0<r_1$ for all sufficiently small nonzero $\eps$. The constants in this calculation may depend on $\beta$.

\section*{AI disclosure.}
 The authors used OpenAI's ChatGPT as an assistive tool in the development of the paper. The authors take full responsibility for all mathematical arguments.

\bibliographystyle{alpha}
\bibliography{ref}
\end{document}